\documentclass[a4paper,reqno,12pt]{amsart}
\usepackage[english]{babel}
\usepackage[T1]{fontenc}
\usepackage[utf8]{inputenc}
\usepackage{lmodern}
\usepackage{mathptmx,amsmath,amssymb}
\usepackage{fullpage,microtype}
\usepackage[unicode,hidelinks]{hyperref}
\hypersetup{pdftitle={Difference envelopes and boundary values in the Cegrell classes},pdfauthor={Thai Duong Do and Van Thien Nguyen},pdflang={en}}
\newtheorem{theorem}{Theorem}[section]
\newtheorem{lemma}[theorem]{Lemma}
\newtheorem{corollary}[theorem]{Corollary}
\newtheorem{proposition}[theorem]{Proposition}
\theoremstyle{definition}
\newtheorem{definition}[theorem]{Definition}
\newtheorem{example}[theorem]{Example}
\theoremstyle{remark}

\newcommand{\E}{\mathcal E}
\newcommand{\N}{\mathcal N}
\newcommand{\F}{\mathcal F}
\newcommand{\D}{\mathbb D}
\newcommand{\C}{\mathbb C}
\newcommand{\B}{\mathbb B}
\newcommand{\PSH}{\operatorname{PSH}}
\renewcommand{\Cap}{\operatorname{Cap}}
\newcommand{\ddc}{dd^c}
\newcommand{\one}{\mathbf 1}
\newcommand{\MA}{\operatorname{MA}}
\numberwithin{equation}{section}
\allowdisplaybreaks[1]
\title[Difference envelopes in the Cegrell classes]{Difference envelopes and boundary values in the Cegrell classes}
\author[Thai Duong Do]{Thai Duong Do}
\author[Van Thien Nguyen]{Van Thien Nguyen}
\subjclass[2020]{Primary 32U15; Secondary 32U20, 32W20}
\keywords{Plurisubharmonic envelope, Cegrell class, maximal function, generalized boundary values, pluricomplex Poisson kernel}
\date{}
\begin{document}

\begin{abstract}
We study the envelopes $P(u_j-u)$ when $u_j\uparrow u$ quasi-everywhere. In Cegrell's class $\E$, we prove that their regularized limit is maximal. The envelopes increase to zero quasi-everywhere if $u_1,u\in\N(h)$ for some $h\in\E$. We also prove this convergence for negative subharmonic functions on every bounded planar domain. For each $n\ge2$, we construct smooth negative maximal functions on the unit ball such that $u_j\uparrow u$ locally uniformly and $P(u_j-u)=u_j$. We determine the limits of the corresponding truncated envelopes.
\end{abstract}
\maketitle

\tableofcontents

\section{Introduction}

Let $D\subset\C^n$ be a domain. We denote by $\PSH^-(D)$ the class of nonpositive plurisubharmonic functions on $D$ that are not identically $-\infty$. An assertion holds quasi-everywhere (q.e.) if it holds outside a pluripolar set. For a measurable function $f\le0$ that admits a plurisubharmonic minorant q.e., we set
$$
P_D(f)=\left(\sup\{v\in\PSH^-(D):v\le f\text{ q.e. in }D\}\right)^*.
$$
Here the star denotes upper semicontinuous regularization. The supremum agrees q.e. with its regularization by the theorem of Bedford and Taylor on negligible sets \cite[Theorem~7.1]{BT}. We write $P$ when the domain is clear. When $u-v$ is used as an obstacle, we take the difference where both functions are finite and set it equal to zero elsewhere. The values on the pole sets do not affect $P_D(u-v)$.

In \cite[\S9.V]{Rash}, Rashkovskii asked whether $P(u_j-u)$ increases to zero whenever a sequence of negative plurisubharmonic functions $u_j$ increases to $u$. We consider the implication
$$
u_j\uparrow u\quad\text{q.e.}\qquad\Longrightarrow\qquad P(u_j-u)\uparrow0\quad\text{q.e.}
$$
Let $\Omega\Subset\C^n$ be a bounded hyperconvex domain. We first study this question in the class $\E(\Omega)$ introduced by Cegrell in \cite[Definition~4.1]{Ceg04}. For $v\in\E(\Omega)$, we denote by $\widetilde v$ its least maximal plurisubharmonic majorant, as in \cite[\S2]{ACCP}.

\begin{theorem}\label{th:main}
Let $u_j,u\in\E(\Omega)$ and assume that $u_j\uparrow u$ q.e. We set
$$
v_j=P(u_j-u),\qquad v=(\sup_jv_j)^*.
$$
Then
$$
(\ddc v)^n=0,\qquad v=\widetilde v=(\sup_j\widetilde v_j)^*.
$$
In particular, $v_j\uparrow0$ q.e. if and only if $\widetilde v_j\uparrow0$ q.e.
\end{theorem}

If $u_1,u\in\N(h)$ for some $h\in\E(\Omega)$, then $u+w\le u_1$ for some $w\in\N(\Omega)$. Hence $w\le v_j\le0$ and $\widetilde v_j=0$. It follows from Theorem~\ref{th:main} that $v_j\uparrow0$ q.e. (see Corollary~\ref{cor:zero}). In dimension one, maximal subharmonic functions are harmonic. Using this fact and an exhaustion argument, we obtain $P_D(u_j-u)\uparrow0$ q.e. on every bounded domain $D\subset\C$ (Corollary~\ref{cor:plane}).

In \cite[\S9.IV]{Rash}, Rashkovskii also asked whether the asymptotic rooftop envelopes (Definition~\ref{def:envelopes}) satisfy
$$
P[u_j](\psi)\uparrow P[u](\psi)\quad\text{q.e.}
$$
for each $\psi\in\PSH^-(D)$ when $u_j\uparrow u$ q.e. We prove this convergence whenever $P(u_j-u)\uparrow0$ q.e. The exceptional set can be chosen independently of $\psi$ (Corollary~\ref{cor:asymptotic}).

For $n\ge2$, the answer to the first question is negative. In \cite[Remark~4.4]{ACLR}, {\AA}hag, Czy\.z, Lu, and Rashkovskii computed the residual function of $\log|z_1|$ on the unit ball. Their computation yields a sequence whose difference envelopes have a nonzero limit (see Section~\ref{sec:ball}). Neither $\log|z_1|$ nor any term of that sequence belongs to $\E(\B^n)$. We will prove that the same failure of convergence occurs for smooth maximal functions in $\E(\B^n)$, even under locally uniform convergence.

\begin{theorem}\label{th:ball}
Let $n\ge2$. For $(z,w)\in\B^n\subset\C\times\C^{n-1}$ and $j\ge1$, we set
$$
\begin{aligned}
u_j(z,w)&=-\operatorname{Re}\frac{1+z}{1-z}
+j\log\left(1+\frac{\|w\|^2}{j|1-z|^2}\right),\\
u(z,w)&=\frac{|z|^2+\|w\|^2-1}{|1-z|^2}.
\end{aligned}
$$
Then $u_j,u$ are smooth negative maximal functions in $\E(\B^n)$, $u_j\uparrow u$ locally uniformly, and $P(u_j-u)=u_j$ for every $j$.
\end{theorem}

The limit $u$ is the pluricomplex Poisson kernel with pole at $(1,0)$ (see the proof of \cite[Theorem~6.3]{BP}). Thus $P(u_j-u)\uparrow u<0$ everywhere on $\B^n$. For bounded maximal functions on the bidisc, Example~\ref{ex:bidisc} gives $P(u_j-u)\uparrow0$ q.e. and $P(u_j-u)(z,0)=-1$ for every $z\in\D$ and every $j$.

For $\phi\in\PSH^-(D)$, the residual function of $\phi$ is
$$
g_\phi=P[\phi](0)=\left(\sup_{m\ge1}P(\min\{\phi+m,0\})\right)^*.
$$
In \cite[\S9.V]{Rash}, Rashkovskii asked whether $g_{P(\phi-g_\phi)}=0$. The example in \cite[Remark~4.4]{ACLR} gives $P(\phi-g_\phi)=\phi$ and $g_\phi\ne0$ for $\phi=\log|z_1|$. We obtain the same identities for a pluriharmonic function in $\E(\B^n)$ with a single boundary singularity.

\begin{corollary}\label{pr:residual}
Let $n\ge2$. For $(z,w)\in\B^n\subset\C\times\C^{n-1}$, we set
$$
\phi(z,w)=-\operatorname{Re}\frac{1+z}{1-z},\qquad
u(z,w)=\frac{|z|^2+\|w\|^2-1}{|1-z|^2}.
$$
Then $\phi\in\E(\B^n)$ is smooth and pluriharmonic, and
$$
g_\phi=u,\qquad P(\phi-g_\phi)=\phi,\qquad
g_{P(\phi-g_\phi)}=u\ne0.
$$
For every $j$ in Theorem~\ref{th:ball}, we have
$$
g_{u_j}=g_u=u,\qquad P[u_j](u)=u\quad\text{and}\quad P[u](u_j)=u_j.
$$
\end{corollary}

It follows from \cite[(4.2)]{ACLR} and \cite[Theorem~8.1]{Rash} that $u_j$ and $u$ can be connected by a plurisubharmonic geodesic for every $j$. Nevertheless, $P(u_j-u)\uparrow u<0$.

For a function $f\le0$ and a real number $c>0$, we set
$$
T_cf=\max\{f,-c\}.
$$
We now determine how the limit of the envelopes in Theorem~\ref{th:ball} depends on the truncation level $c$.

\begin{theorem}\label{th:truncation}
Let $u_j,u$ be as in Theorem~\ref{th:ball}. For every $c>0$,
$$
v_{j,c}:=P\bigl(T_c(u_j-u)\bigr)=P\bigl(T_cu_j-T_cu\bigr).
$$
The function $v_{j,c}$ is bounded and maximal. If $c_j>0$ and $c_j/j\to b\in[0,\infty]$, then $v_{j,c_j}\to\kappa(b)u$ locally uniformly. Here $\kappa(0)=0$, $\kappa(\infty)=1$, and for $0<b<\infty$,
$$
\kappa(b)=\frac{b}{q},\qquad q-\log(1+q)=b,\quad q>0.
$$
\end{theorem}

For fixed $j$ and $c$, we also compute $v_{j,c}$ explicitly. Theorem~\ref{th:chord} gives a necessary and sufficient condition for the same formula to hold for a class of convex functions $f$ on $[0,1]$.

The paper is organized as follows. In Section~\ref{sec:prelim}, we recall the properties of the Cegrell classes and of plurisubharmonic envelopes used in the proofs. In Section~\ref{sec:proofs}, we prove the main results and compute the truncated envelopes. In Appendix~\ref{app:three}, we construct a strictly convex function $f$ for which the condition in Theorem~\ref{th:chord} fails.

\section{Preliminaries}\label{sec:prelim}

In this section, we recall some basic facts about the Cegrell classes, generalized boundary values, and plurisubharmonic envelopes. For a systematic account of the complex Monge--Amp\`ere operator in the Cegrell classes, we refer to \cite{Ceg98,Ceg04,Czyz09}. For the theory of rooftop envelopes and its applications to plurisubharmonic geodesics, see \cite{ACLR,Rash,Rash23}. We use the normalization
$$
\ddc=\frac{i}{\pi}\partial\bar\partial,\qquad \MA(v)=(\ddc v)^n.
$$

Cegrell used the class $\E_0$ as the basic approximation class in his study of pluricomplex energy \cite[\S2]{Ceg98}. The classes $\F$ and $\E$ arise in his more general treatment of the complex Monge--Amp\`ere operator \cite{Ceg04}. See also \cite[Chapter~2]{Czyz09}.

\begin{definition}\label{def:classes}
Let $\Omega\Subset\C^n$ be bounded and hyperconvex, that is, $\Omega$ admits a negative plurisubharmonic exhaustion function. The class $\E_0(\Omega)$ consists of the bounded functions $v\in\PSH^-(\Omega)$ such that
$$
\lim_{z\to\zeta}v(z)=0\quad(\zeta\in\partial\Omega),\qquad
\int_\Omega\MA(v)<\infty.
$$
The class $\F(\Omega)$ consists of the functions $v$ for which there exists a sequence $v_j\in\E_0(\Omega)$ satisfying
$$
v_j\downarrow v,\qquad \sup_j\int_\Omega\MA(v_j)<\infty.
$$
A function $v\in\PSH^-(\Omega)$ belongs to $\E(\Omega)$ if, for every open set $U\Subset\Omega$, there exists $w\in\F(\Omega)$ such that $v=w$ on $U$.
\end{definition}

For the stability of $\E$ and continuity under decreasing limits, see \cite[\S4]{Ceg04}. The characterization of maximal functions is given in \cite[Proposition~2.2]{Blocki}.

\begin{proposition}\label{prop:class-properties}
The class $\E(\Omega)$ is a convex cone and contains every locally bounded function in $\PSH^-(\Omega)$. If $v\in\E(\Omega)$ and $v\le w\le0$ with $w\in\PSH(\Omega)$, then $w\in\E(\Omega)$. If $v_j,v\in\E(\Omega)$ and $v_j\downarrow v$, then $\MA(v_j)\rightharpoonup\MA(v)$ locally weakly. A function $v\in\E(\Omega)$ is maximal if and only if $\MA(v)=0$.
\end{proposition}

We next recall how sweeping yields the least maximal plurisubharmonic majorant of a function in $\E$. This construction allows us to prescribe generalized boundary values even for functions that do not extend continuously to $\overline{\Omega}$. We refer to \cite{CegDir}, \cite[Definitions~2.2--2.3]{ACCP}, and \cite[Definitions~4.4--4.5]{Czyz09}.

\begin{definition}\label{def:sweeping}
Let $(\Omega_\ell)$ be an exhaustion of $\Omega$ by smoothly bounded strictly pseudoconvex domains with $\Omega_\ell\Subset\Omega_{\ell+1}$. For $v\in\E(\Omega)$, we set
$$
v^\ell=\left(\sup\{w\in\PSH^-(\Omega):w\le v\text{ on }\Omega\setminus\Omega_\ell\}\right)^*,
\qquad \widetilde v=(\sup_\ell v^\ell)^*.
$$
Define
$$
\N(\Omega)=\{v\in\E(\Omega):\widetilde v=0\}.
$$
For $h\in\E(\Omega)$, define
$$
\N(\Omega,h)=\{v\in\E(\Omega):h+w\le v\le h\text{ for some }w\in\N(\Omega)\}.
$$
We omit $\Omega$ from these notations when the domain is fixed.
\end{definition}

The following properties follow from the definition of sweeping and the results in \cite[\S2]{ACCP}. For the characterizations of maximal functions in $\E$ and of the class $\N$ in terms of sweeping, see also \cite[Corollary~4.6 and Proposition~4.7]{Czyz09}.

\begin{proposition}\label{prop:sweeping}
For $v\in\E$, the function $\widetilde v$ is its least maximal plurisubharmonic majorant. The class $\N$ is a convex cone and $\F\subset\N$. If $v,w\in\E$ and $c>0$, then
$$
\widetilde v+\widetilde w\le\widetilde{v+w},\qquad
\widetilde{cv}=c\widetilde v.
$$
Moreover, $v\le w$ implies $\widetilde v\le\widetilde w$.
\end{proposition}

We use the following notation on any domain $D\subset\C^n$. If $u,v\in\PSH(D)$ and $\min\{u,v\}$ is nonpositive and admits a plurisubharmonic minorant, we write
$$
P(u,v)=P(\min\{u,v\})
$$
for the rooftop envelope of $u$ and $v$. Since $\min\{u,v\}$ is upper semicontinuous, $P(u,v)$ is its largest plurisubharmonic minorant. For $u,v\in\PSH^-(D)$, we have
$$
u+v\le P(u,v)\le\min\{u,v\}.
$$
For $D=\Omega$ and $u,v\in\E$, Proposition~\ref{prop:class-properties} gives $P(u,v)\in\E$.

Rashkovskii \cite{Rash17} used rooftop envelopes to study local geodesics in the Cegrell class $\F_1$. For their role in the study of singularities and geodesic connectivity, see \cite{ACLR,Rash}. We refer to \cite[\S7]{Rash23} for a survey of rooftop and asymptotic rooftop envelopes.

We follow \cite[Definition~2.3]{ACLR} for plurisubharmonic envelopes and \cite[\S\S3,7]{Rash} for residual functions and asymptotic envelopes.

\begin{definition}\label{def:envelopes}
For $v,\psi\in\PSH^-(D)$, we define the asymptotic rooftop envelope of $v$ with respect to $\psi$ and the residual function of $v$ by
$$
P_D[v](\psi)=\left(\sup_{m\ge1}P_D(v+m,\psi)\right)^*
\quad\text{and}\quad
g_v=P_D[v](0),
$$
respectively. Here $m$ runs through the positive integers.
\end{definition}

For the corresponding definitions for $m$-subharmonic functions, see \cite[\S4 and Definition~5.6]{ACLR24}.

The following envelope properties will be used below (see \cite[Proposition~2.1]{Rash}).

\begin{proposition}\label{prop:envelope-properties}
Let $f\le0$ be measurable on $D$ and admit a plurisubharmonic minorant q.e. Then $P(f)\in\PSH^-(D)$ and $P(f)\le f$ q.e. If $f$ is upper semicontinuous, this inequality holds everywhere. The operator $P$ is monotone. If $f_j\le0$ are measurable and $f_j\downarrow f$ q.e., then $P(f_j)\downarrow P(f)$. For bounded measurable functions $f,h\le0$, we have
$$
\sup_D|P(f)-P(h)|\le\sup_D|f-h|.
$$
\end{proposition}

For the last estimate, we set $t=\sup_D|f-h|$. Then $P(f)-t\le h$ and $P(h)-t\le f$ q.e. Hence $P(f)-t\le P(h)$ and $P(h)-t\le P(f)$.

We recall the Bedford--Taylor capacity from \cite{BT}.

\begin{definition}\label{def:capacity}
For a Borel set $A\subset\Omega$, define
$$
\Cap(A,\Omega)=\sup\left\{\int_A\MA(v):v\in\PSH(\Omega),\ -1\le v\le0\right\}.
$$
A sequence $v_j$ converges to $v$ locally in capacity if, for every $K\Subset\Omega$ and $t>0$,
$$
\Cap(K\cap\{|v_j-v|>t\},\Omega)\longrightarrow0.
$$
A function $h$ is quasi-continuous on $\Omega$ if, for every $t>0$, there exists an open set $G\subset\Omega$ such that $\Cap(G,\Omega)<t$ and $h$ is continuous on $\Omega\setminus G$. A Borel set $A\subset\Omega$ is quasi-open if for every $t>0$ there exists an open set $U\subset\Omega$ with $\Cap(A\mathbin{\triangle} U,\Omega)<t$.
\end{definition}

Plurisubharmonic functions are locally quasi-continuous. If $(v_j)$ is an increasing sequence in $\PSH^-(\Omega)$ and $v=(\sup_jv_j)^*$, then $v_j\to v$ q.e. and locally in capacity (see \cite{BT} and \cite[\S2]{ACLR}).

The weak convergence in the next proposition follows from \cite[\S1]{Ceg}. Indeed, for $w_1,\ldots,w_n\in\PSH(\Omega)$ with $-1\le w_k\le0$, positivity of the mixed products gives
$$
\ddc w_1\wedge\cdots\wedge\ddc w_n
\le \frac{n^n}{n!}\,\MA\!\left(\frac{w_1+\cdots+w_n}{n}\right).
$$
Taking $w_n$ to be the fixed test function defining $C_{n-1}$ in \cite[\S2]{Ceg}, we obtain
$$
C_{n-1}(A)\le\frac{n^n}{n!}\Cap(A,\Omega).
$$
The estimate for quasi-open sets is \cite[Lemma~2.4]{ACLR}.

\begin{proposition}\label{prop:capacity-convergence}
Suppose that $v_j,v\in\E$ and $v_j\to v$ locally in capacity. If there exists $w\in\E$ such that $v_j\ge w$ for every $j$, then $\MA(v_j)\rightharpoonup\MA(v)$ locally weakly. If $-c\le v_j\le0$ for some $c>0$ and every $j$ and $A\Subset\Omega$ is quasi-open, then
\begin{equation}\label{eq:bt}
\int_A\MA(v)\le\liminf_j\int_A\MA(v_j).
\end{equation}
For $-c\le v\le0$ and every Borel set $A$, one has $\MA(v)(A)\le c^n\Cap(A,\Omega)$.
\end{proposition}

We recall the decomposition of the Monge--Amp\`ere measure of a function in $\E$ into its regular and singular parts. For the decomposition of positive measures, see \cite[Theorem~5.11]{Ceg04} and \cite[Theorem~5.6]{Czyz09}. Nguyen and Ph{\d a}m proved a decomposition theorem for mixed Monge--Amp\`ere measures in \cite[Theorem~4.5]{NP09}. We use the terminology of \cite[\S2]{ACLR}.

\begin{definition}\label{def:measure-parts}
For $v\in\E$, we set
$$
S(v)=\one_{\{v=-\infty\}}\MA(v),\qquad
R(v)=\one_{\{v>-\infty\}}\MA(v).
$$
Then $\MA(v)=R(v)+S(v)$, and $R(v)$ vanishes on every pluripolar set.
\end{definition}

The comparison on pluripolar sets and the mixed estimate below were proved in \cite[Lemmas~4.1 and 4.4]{ACCP}. The assertion for bounded differences follows from the same comparison (see also \cite[Lemma~3.2]{ACLR}).

\begin{proposition}\label{prop:polar-comparison}
If $u,v\in\E$ and $u\le v$, then $S(u)\ge S(v)$. If $u-v$ is bounded outside the pole sets, then $S(u)=S(v)$. For $v_1,\ldots,v_n\in\E$ and a relatively compact pluripolar Borel set $A$, one has
$$
\int_A\ddc v_1\wedge\cdots\wedge\ddc v_n
\le\prod_{k=1}^n\left(\int_A\MA(v_k)\right)^{1/n}.
$$
\end{proposition}

The convergence of the regular and singular parts along increasing sequences follows from \cite[Corollary~2.6]{ACLR}, since convergence quasi-everywhere implies convergence almost everywhere.

The concentration of the regular part of the Monge--Amp\`ere measure on the contact set is established in \cite[Theorem~2.7]{ACLR}. For the corresponding result for quasi-continuous obstacles on compact K\"ahler manifolds, see \cite[Theorem~2.2]{DDL25}. The estimate for difference envelopes follows from \cite[Corollary~2.10]{ACLR}, since $P(\min\{u-v,0\})=P(u-v)$ when $u\le v$.

\begin{proposition}\label{prop:contact}
If $v_j\in\E$ increases q.e. to $v\in\E$, then
$$
R(v_j)\rightharpoonup R(v),\qquad S(v_j)\rightharpoonup S(v)
$$
locally weakly. If $h\le0$ is quasi-continuous on $\Omega$ and $P(h)\in\E$, then
$$
\one_{\{P(h)<h\}}R(P(h))=0.
$$
If $u,v\in\E$ and $u\le v$, then $R(P(u-v))$ is carried by the contact set
$$
\{u>-\infty\}\cap\{v>-\infty\}\cap\{P(u-v)=u-v\},
$$
and
$$
R(P(u-v))\le R(u).
$$
\end{proposition}

We verify the quasi-continuity required for the obstacle $h=u-v$. We set $Z=\{u=-\infty\}\cup\{v=-\infty\}$ and $h=0$ on $Z$. Let $V_k\Subset V_{k+1}\Subset\Omega$ be open sets exhausting $\Omega$. Fix $t>0$. Since $Z$ is pluripolar and $u,v$ are locally quasi-continuous, we can choose open sets $G_k\subset V_k$ such that
$$
Z\cap V_k\subset G_k,\qquad \Cap(G_k,\Omega)<2^{-k}t
$$
and $u,v$ are finite and continuous on $V_k\setminus G_k$. For $G=\bigcup_{k\ge1}G_k$, we have
$$
\Cap(G,\Omega)<t\quad\text{and}\quad h|_{\Omega\setminus G}\ \text{is continuous}.
$$
Hence \cite[Theorem~2.7]{ACLR} applies to $P_\Omega(h)$. Since $R(P_\Omega(h))(Z)=0$, the contact set can be restricted to $\Omega\setminus Z$.

We will also use the locality of the Monge--Amp\`ere operator under truncation. More precisely, if $v\in\E$ and $c>0$, then
$$
\one_{\{v>-c\}}\MA(v)=\one_{\{v>-c\}}\MA(T_cv).
$$
This identity follows by applying \cite[Theorem~4.1]{NP09} successively to the factors of the mixed Monge--Amp\`ere product.

\section{Proofs of the main results}\label{sec:proofs}
\subsection{The measure of a difference envelope}\label{sec:boundary}

In \cite[Lemma~3.3]{ACLR}, $u$ is assumed to be more singular than $v$ locally, and their singular measures are assumed equal. For an ordered pair $u\le v$, the same truncation retains the term $S(v)$ even when $S(u)$ and $S(v)$ differ. This term will control the singular part of the limiting envelope.

\begin{lemma}\label{lem:polar}
Let $u,v\in\E$, $u\le v$, and $w=P(u-v)$. Then
$$
\MA(w)\le\MA(u)-S(v),\qquad S(w)\le S(u)-S(v).
$$
\end{lemma}
\begin{proof}
We observe that $u\le u-v$ q.e. Hence $u\le w\le0$ and $w\in\E$. For $j\in\mathbb N$, we set
$$
u_j=\max\{u,v-j\},\qquad w_j=P(u_j-v).
$$
Since $v-j\le u_j\le v$, it follows from Proposition~\ref{prop:polar-comparison} that $S(u_j)=S(v)$. Moreover, $-j\le w_j\le0$. By applying Proposition~\ref{prop:contact}, we obtain
$$
\MA(w_j)=R(w_j)\le R(u_j)=\MA(u_j)-S(v).
$$
We have $u_j\downarrow u$ and $w_j\downarrow w$. The latter assertion follows from Proposition~\ref{prop:envelope-properties}, since $u_j-v\downarrow u-v$ outside the pole sets. The functions $u_j,w_j$ have the common lower bound $u\in\E$. It thus follows from decreasing continuity that
$$
\MA(w)\le\MA(u)-S(v).
$$
On $\{w=-\infty\}$, the measure $R(u)$ vanishes. Since $S(u)-S(v)$ is a positive measure, restriction to this set gives
$$
S(w)\le\one_{\{w=-\infty\}}(S(u)-S(v))\le S(u)-S(v).
$$
The proof is completed.
\end{proof}

The next corollary gives a lower bound for the singular mass of the envelope.

\begin{corollary}\label{cor:polar-lower}
Under the assumptions of Lemma~\ref{lem:polar}, let $A\Subset\Omega$ be a pluripolar Borel set. We set $a_\varphi=S(\varphi)(A)$ for $\varphi\in\E$. Then
$$
(a_u^{1/n}-a_v^{1/n})^n\le a_w\le a_u-a_v.
$$
If $n=1$, then $S(w)=S(u)-S(v)$. If $a_v=0$, then $a_w=a_u$ in every dimension.
\end{corollary}
\begin{proof}
Since $w=P(u-v)\le u-v$ q.e., we have $w+v\le u$ q.e., hence everywhere by plurisubharmonicity. Proposition~\ref{prop:polar-comparison} gives
$$
a_u\le\int_A(\ddc(w+v))^n.
$$
For $1\le k<n$, Proposition~\ref{prop:polar-comparison} gives
$$
\int_A(\ddc w)^k\wedge(\ddc v)^{n-k}
\le a_w^{k/n}a_v^{(n-k)/n}.
$$
The regular measure parts vanish on $A$. By expanding the Monge--Amp\`ere power, we obtain
$$
a_u\le a_w+a_v+\sum_{k=1}^{n-1}\binom nk a_w^{k/n}a_v^{(n-k)/n}
=(a_w^{1/n}+a_v^{1/n})^n.
$$
Since $a_u\ge a_v$, we obtain the lower bound. The upper bound follows from Lemma~\ref{lem:polar}. When $n=1$, the bounds agree on every relatively compact pluripolar Borel set. The singular measures are carried by the union of the pole sets of $u,v,w$, so exhaustion gives $S(w)=S(u)-S(v)$. The case $a_v=0$ follows directly from the two bounds.
\end{proof}

The following example shows that the upper bound can be strict in higher dimensions.

\begin{example}\label{ex:polar-mass}
Let $g(z)=\log\|z\|$ on $\B^n$ and take $u=(a+b)g$, $v=bg$, where $a,b>0$. Then
$$
P(u-v)=ag,\qquad \MA(g)=\delta_0.
$$
For $A=\{0\}$, the lower bound in Corollary~\ref{cor:polar-lower} is $a^n$, while the upper bound is $(a+b)^n-b^n$. These quantities are different when $n>1$.
\end{example}

We now prove the maximality of the limiting envelope.

\begin{proof}[Proof of Theorem~\ref{th:main}]
Since $u_j\le u_{j+1}\le u$ q.e., these inequalities hold everywhere by plurisubharmonicity. The envelopes increase and satisfy
$$
u_1\le v_j\le v\le0.
$$
Hence $v_j,v\in\E$. It follows from Lemma~\ref{lem:polar} and Proposition~\ref{prop:polar-comparison} that
$$
0\le S(v)\le S(v_j)\le S(u_j)-S(u).
$$
It follows from Proposition~\ref{prop:contact} that $S(u_j)\rightharpoonup S(u)$. Testing the preceding inequalities against nonnegative compactly supported continuous functions, we obtain $S(v)=0$.

We will prove that $R(v)=0$. If $v=0$, there is nothing to prove. Otherwise, the strong maximum principle implies $v<0$. Fix an open set $U\Subset\Omega$ and choose $t>0$ such that
$$
\sup_{\overline U}v<-2t.
$$
For each integer $k\ge1$, we set
$$
E_k=U\cap\{v_1>-k\}.
$$
The set $E_k$ is quasi-open. Since $v_j\ge v_1>-k$ on $E_k$, locality under truncation gives
$$
\one_{E_k}\MA(T_kv_j)=\one_{E_k}R(v_j).
$$
Let $C_j=\{u_j>-\infty\}\cap\{u>-\infty\}\cap\{v_j=u_j-u\}$. Proposition~\ref{prop:contact} gives $R(v_j)(\Omega\setminus C_j)=0$. On $E_k\cap C_j$, we have
$$
u_j-u=v_j\le v<-2t.
$$
Since $-k\le T_kv_j\le0$, Proposition~\ref{prop:capacity-convergence} gives
\begin{align*}
\int_{E_k}\MA(T_kv_j)
&=\int_{E_k\cap C_j}\MA(T_kv_j)\\
&\le k^n\Cap\bigl(\overline U\cap\{u-u_j>t\},\Omega\bigr)
\longrightarrow0.
\end{align*}
Here we used the local convergence of $u_j$ to $u$ in capacity. For fixed $k$, we also have $T_kv_j\to T_kv$ locally in capacity. By applying \eqref{eq:bt} on the fixed quasi-open set $E_k$ and using $v\ge v_1>-k$ there, we obtain
$$
\MA(v)(E_k)=\MA(T_kv)(E_k)
\le\liminf_{j\to\infty}\MA(T_kv_j)(E_k)=0.
$$
Moreover,
$$
U\setminus\bigcup_{k\in\mathbb N}E_k\subset\{v_1=-\infty\}.
$$
The measure $R(v)$ vanishes on this set, and $S(v)=0$. Hence $\MA(v)(U)=0$. Since $U\Subset\Omega$ was arbitrary, $v$ is maximal.

We have $v=\widetilde v$. Since $v$ is a maximal majorant of $v_j$,
$$
v_j\le\widetilde v_j\le v.
$$
Taking regularized suprema gives $v=(\sup_j\widetilde v_j)^*$. Each increasing supremum agrees q.e. with its regularization, which proves the last assertion.
\end{proof}

\subsection{Comparison of generalized boundary values}\label{sec:boundary-values}

The next corollary gives a sufficient condition for convergence to zero.

\begin{corollary}\label{cor:zero}
Under the assumptions of Theorem~\ref{th:main}, suppose that $u+w\le u_1$ for some $w\in\N$. Then $v_j\uparrow0$ q.e. This conclusion holds if $u_1\in\N$, and also if $u_1,u\in\N(h)$ for the same $h\in\E$.
\end{corollary}
\begin{proof}
Since $w\le u_1-u\le u_j-u$ q.e., we have
$$
w\le v_j\le0,\qquad 0=\widetilde w\le\widetilde v_j\le0.
$$
It follows from Theorem~\ref{th:main} that $v_j\uparrow0$ q.e. If $u_1\in\N$, take $w=u_1$. If $u_1,u\in\N(h)$, choose $w\in\N$ such that $h+w\le u_1$ and use $u\le h$.
\end{proof}

We next compare $\widetilde{P(u-v)}$ and $P(\widetilde u-\widetilde v)$ for $u\le v$.

\begin{proposition}\label{prop:endpoints}
Let $u,v\in\E$ with $u\le v$. We set
$$
h=\widetilde u,\quad g=\widetilde v,\quad w=P(u-v),\quad
w_0=P(u-h),\quad \varphi=P(h-g).
$$
Then $\varphi$ is maximal and
$$
\widetilde w_0+\varphi\le\widetilde w\le \varphi.
$$
For fixed $u\in\E$, the identity
$$
\widetilde{P(u-v)}=P(\widetilde u-\widetilde v)
$$
holds for every $v\in\E$ with $v\ge u$ if and only if $u\in\N(\widetilde u)$. It suffices to test this identity at $v=\widetilde u$.
\end{proposition}
\begin{proof}
We have $h\le g$ and $\MA(h)=0$. It follows from Lemma~\ref{lem:polar} that $\MA(\varphi)=0$, so $\varphi$ is maximal. Since $w=P(u-v)$, we have $w+v\le u$ on $\Omega$. Proposition~\ref{prop:sweeping} gives
$$
\widetilde w+g=\widetilde w+\widetilde v\le\widetilde{w+v}\le\widetilde u=h.
$$
Hence $\widetilde w\le P(h-g)=\varphi$.

On the other hand,
$$
w_0+h\le u,\qquad \varphi+g\le h,\qquad v\le g.
$$
Thus $w_0+\varphi+v\le u$ and $w_0+\varphi\le P(u-v)=w$. Since $\varphi=\widetilde\varphi$, Proposition~\ref{prop:sweeping} gives
$$
\widetilde w_0+\varphi=\widetilde w_0+\widetilde\varphi\le\widetilde{w_0+\varphi}\le\widetilde w.
$$

If $u\in\N(h)$, choose $\psi\in\N$ such that $h+\psi\le u$. Then $\psi\le w_0\le0$, so $\widetilde w_0=0$. The two bounds imply $\widetilde w=\varphi$. Conversely, take $v=h$. In this case $\varphi=P(0)=0$ and $w=w_0$. The asserted identity implies $\widetilde w_0=0$. Hence
$$
w_0\in\N,\qquad h+w_0\le u\le h,
$$
which proves $u\in\N(h)$.
\end{proof}

In \cite[\S6(3)]{ACLR}, the authors ask whether $u\in\N(\widetilde u)$ for every $u\in\E$. It follows from \cite[Theorem~5.1]{ACLR} that $u\in\N(\widetilde u)$ if
$$
\int_\Omega(-\psi)\MA(u)<\infty
$$
for some strictly negative $\psi\in\PSH(\Omega)$.

\begin{proposition}\label{prop:pair-stability}
Let $u\le v$ and $u_0\le v_0$ be two pairs in $\E$. Suppose that
$$
u_0+\psi_u\le u\le u_0,\qquad
v_0+\psi_v\le v\le v_0
$$
for some $\psi_u,\psi_v\in\N$. Then
$$
\widetilde u=\widetilde u_0,\qquad \widetilde v=\widetilde v_0,\qquad
\widetilde{P(u-v)}=\widetilde{P(u_0-v_0)}.
$$
If $u_0=a \varphi$ and $v_0=b \varphi$, where $\varphi\in\E$ and $a\ge b>0$, then
$$
\widetilde{P(u-v)}=(a-b)\widetilde\varphi
=P(\widetilde u-\widetilde v).
$$
Here $(a-b)\widetilde\varphi$ denotes the zero function if $a=b$.
\end{proposition}
\begin{proof}
It follows from Proposition~\ref{prop:sweeping} that
$$
\widetilde u_0=\widetilde u_0+\widetilde\psi_u
\le\widetilde{u_0+\psi_u}\le\widetilde u\le\widetilde u_0.
$$
Hence $\widetilde u=\widetilde u_0$. Similarly, $\widetilde v=\widetilde v_0$. We set $w=P(u-v)$ and $w_0=P(u_0-v_0)$. Then
\begin{align*}
w_0+\psi_u+v&\le w_0+\psi_u+v_0\le u_0+\psi_u\le u,\\
w+\psi_v+v_0&\le w+v\le u\le u_0.
\end{align*}
Thus $w_0+\psi_u\le w$ and $w+\psi_v\le w_0$. Since $\widetilde\psi_u=\widetilde\psi_v=0$, Proposition~\ref{prop:sweeping} gives
\begin{align*}
\widetilde w_0&=\widetilde w_0+\widetilde\psi_u\le\widetilde{w_0+\psi_u}\le\widetilde w,\\
\widetilde w&=\widetilde w+\widetilde\psi_v\le\widetilde{w+\psi_v}\le\widetilde w_0.
\end{align*}
If $a>b$, then $w_0=(a-b)\varphi$ and
$$
\widetilde w=\widetilde{(a-b)\varphi}=(a-b)\widetilde\varphi
=P(a\widetilde\varphi-b\widetilde\varphi)=P(\widetilde u-\widetilde v).
$$
If $a=b$, then $w_0=0$ and $\widetilde u=\widetilde v$.
\end{proof}

For instance, the pairs $(0,0)$ and $(\varphi,0)$ in Proposition~\ref{prop:pair-stability}, with $0\ne\varphi\in\E_0(\Omega)$, have difference envelopes $0$ and $\varphi$, respectively. Both envelopes have least maximal majorant zero.

We now express the criterion in Theorem~\ref{th:main} in terms of the maximal majorants of the given sequence.

\begin{proposition}\label{prop:boundary}
Under the assumptions of Theorem~\ref{th:main}, let $h_j=\widetilde u_j$ and $h=\widetilde u$. Then $h_j\uparrow h$ q.e. Moreover, the following assertions hold.
\begin{enumerate}
\item[(i)] If $u_j\in\N(h_j)$ for every $j$, then $\widetilde v_j=P(h_j-h)$.
\item[(ii)] If $h$ is pluriharmonic, then
$$
\widetilde v_j=h_j-h\quad\text{and}\quad v_j\uparrow0\quad\text{q.e.}
$$
\end{enumerate}
\end{proposition}
\begin{proof}
We set $h_\infty=(\sup_jh_j)^*$. Since $u_1\le h_j\le h_{j+1}\le h$, we have $h_\infty\in\E$ and $h_j\to h_\infty$ locally in capacity. It follows from Proposition~\ref{prop:capacity-convergence} that
$$
\MA(h_\infty)=\lim_j\MA(h_j)=0.
$$
Moreover, $u\le h_\infty\le h$. Since $h$ is the least maximal majorant of $u$, we obtain $h_\infty=h$. Applying Proposition~\ref{prop:endpoints} to $u_j,u$ gives~(i).

To prove (ii), we assume only that $h$ is pluriharmonic. Then $u_j-h\in\PSH^-(\Omega)$ and
$$
u_j-h\le u_j-u\quad\text{q.e.}
$$
Hence $u_j\le v_j+h\le\widetilde v_j+h$. The function $\widetilde v_j+h$ is maximal, so $h_j\le\widetilde v_j+h$. On the other hand, Proposition~\ref{prop:endpoints} gives
$$
\widetilde v_j\le P(h_j-h)=h_j-h.
$$
It follows that $\widetilde v_j=h_j-h$. Since $h_j\uparrow h$ q.e., Theorem~\ref{th:main} implies $v_j\uparrow0$ q.e.
\end{proof}

Under the assumptions of Theorem~\ref{th:main}, suppose further that $c_j\downarrow1$, $c_j>1$, and
$$
c_ju+\psi_j\le u_j\le c_ju\quad\text{for some }\psi_j\in\N.
$$
Applying Proposition~\ref{prop:pair-stability} to the pairs $(u_j,u)$ and $(c_ju,u)$, we obtain
$$
\widetilde v_j=(c_j-1)\widetilde u\uparrow0\quad\text{q.e.}
$$
It follows from Theorem~\ref{th:main} that $v_j\uparrow0$ q.e.

We now prove the one-dimensional case of Rashkovskii's question in \cite[\S9.V]{Rash}. We first apply Proposition~\ref{prop:boundary}(ii) on smooth subdomains and then construct minorants on the whole domain.

\begin{corollary}\label{cor:plane}
Let $D\subset\C$ be a bounded domain. If $u_j,u\in\PSH^-(D)$ and $u_j\uparrow u$ q.e., then $P_D(u_j-u)\uparrow0$ q.e. on $D$.
\end{corollary}
\begin{proof}
Let $D_k\Subset D_{k+1}\Subset D$ be smoothly bounded domains exhausting $D$. Fix $k$. We first verify that $\varphi|_{D_k}\in\E(D_k)$ for each $\varphi\in\PSH^-(D)$. The measure $\mu=\ddc \varphi|_{D_k}$ has finite mass since $D_k\Subset D$. Let $G_k\mu$ denote its negative Green potential on $D_k$. The Poisson--Jensen formula (see \cite[\S4.5]{Ransford}) gives
$$
\varphi=G_k\mu+g\quad\text{on }D_k,
$$
where $g\le0$ is harmonic. Let $K_m$ be compact sets increasing to $D_k$ and set
$$
\varphi_m=\max\{G_k(\one_{K_m}\mu),-m\}.
$$
The potential $G_k(\one_{K_m}\mu)$ tends to zero at the boundary of $D_k$. Hence $\varphi_m$ agrees with this potential outside a compact subset of $D_k$. It follows that
$$
\int_{D_k}\ddc \varphi_m=\mu(K_m)\le\mu(D_k),\qquad \varphi_m\downarrow G_k\mu.
$$
Thus $\varphi_m\in\E_0(D_k)$ and $G_k\mu\in\F(D_k)$. Since $g$ is locally bounded, we obtain $\varphi|_{D_k}\in\E(D_k)$.

The domain $D_k$ is hyperconvex. In dimension one the least maximal majorant of $u|_{D_k}$ is harmonic. Applying Proposition~\ref{prop:boundary}(ii) on $D_k$, we obtain
\begin{equation}\label{eq:plane-local}
\psi_{j,k}:=P_{D_k}(u_j-u)\uparrow0\quad\text{q.e. on }D_k\quad(j\to\infty).
\end{equation}

Let $h_k$ be the harmonic extension of $u_k|_{\partial D_k}$ obtained by taking continuous nonpositive boundary functions decreasing to $u_k|_{\partial D_k}$ and passing to the limit of their harmonic extensions. These extensions majorize $u_k$ on $D_k$. Hence their limit is harmonic by Harnack's theorem and
$$
u_k\le h_k\le0\quad\text{on }D_k,\qquad
\limsup_{D_k\ni z\to\zeta}h_k(z)\le u_k(\zeta)\quad(\zeta\in\partial D_k).
$$
Since $u_k\le u_{k+1}\le h_{k+1}$ on $\partial D_k$, the maximum principle gives $h_k\le h_{k+1}$ on $D_k$. It follows that $h_k\uparrow h$ on $D$, where $h$ is harmonic and $u\le h\le0$.

For $j\ge k$, we set
$$
w_{j,k}=
\begin{cases}
\max\{u_k-h,h_k-h+\psi_{j,k}\}&\text{on }D_k,\\
u_k-h&\text{on }D\setminus D_k.
\end{cases}
$$
For every $\zeta\in\partial D_k$, we have
$$
\limsup_{D_k\ni z\to\zeta}(h_k-h+\psi_{j,k})(z)\le u_k(\zeta)-h(\zeta).
$$
The pasting lemma gives $w_{j,k}\in\PSH^-(D)$. Since $u_k-h\le u_j-u$ q.e. on $D$ and $h_k-h+\psi_{j,k}\le \psi_{j,k}$ on $D_k$, we obtain
$$
0\ge P_D(u_j-u)\ge w_{j,k}\ge h_k-h+\psi_{j,k}\quad\text{on }D_k.
$$
Letting $j\to\infty$ in view of \eqref{eq:plane-local}, we get
$$
0\ge\lim_jP_D(u_j-u)\ge h_k-h\quad\text{q.e. on }D_k.
$$
The union of the exceptional sets over $k$ is polar. Letting $k\to\infty$ outside this union proves the assertion.
\end{proof}

On $\D$, let $u(z)=\log|z|$ and $u_j=(1+j^{-1})u$. Then $u_j\uparrow u$ everywhere and
$$
P(u_j-u)=j^{-1}\log|z|\quad\text{on }\D,\qquad P(u_j-u)(0)=-\infty
$$
for every $j$. Thus the conclusion of Corollary~\ref{cor:plane} need not hold at every point.

We now consider the question on convergence of asymptotic rooftop envelopes in \cite[\S9.IV]{Rash}.

\begin{corollary}\label{cor:asymptotic}
Let $D\subset\C^n$ be a domain and let $u_j,u\in\PSH^-(D)$ satisfy $u_j\uparrow u$ q.e. Assume that $P_D(u_j-u)\uparrow0$ q.e. Then there exists a pluripolar set $Z\subset D$ such that for every $\psi\in\PSH^-(D)$,
$$
P_D[u_j](\psi)\uparrow P_D[u](\psi)\quad\text{on }D\setminus Z.
$$
This holds on every bounded planar domain and, in any dimension, under the assumptions of Corollary~\ref{cor:zero}.
\end{corollary}
\begin{proof}
We write $P=P_D$ and $v_j=P(u_j-u)$. Since $v_j+u\le u_j\le u$ and $v_j\le0$, for every positive integer $m$ we have
$$
v_j+P(u+m,\psi)\le P(u_j+m,\psi)\le P(u+m,\psi).
$$
Taking suprema over $m$ gives
$$
v_j+P[u](\psi)\le P[u_j](\psi)\le P[u](\psi)
$$
q.e., hence everywhere by plurisubharmonicity. The middle term increases with $j$. We can therefore take $Z=\{z\in D:\sup_j v_j(z)<0\}$ for all $\psi$. The last assertion follows from Corollaries~\ref{cor:zero} and~\ref{cor:plane}.
\end{proof}

We next study the generalized boundary values of sums of one-variable functions.

\begin{proposition}\label{prop:polydisc}
Let $u_1,\ldots,u_n$ be nonpositive subharmonic functions on $\D$, and suppose that
$$
v(z)=\sum_{k=1}^nu_k(z_k)\in\E(\D^n).
$$
Let $h_k$ be the least harmonic majorant of $u_k$. We set $g_k=u_k-h_k$. Then
$$
\varphi(z)=\max_{1\le k\le n}g_k(z_k)\in\N(\D^n),\qquad
\widetilde v+\varphi\le v\le\widetilde v.
$$
In particular, $v\in\N(\widetilde v)$.
\end{proposition}
\begin{proof}
For each $k$, we set
$$
w_k(z)=h_k(z_k)+\sum_{j\ne k}u_j(z_j).
$$
Since $u_k\le h_k\le0$, we have $v\le w_k\le0$ and
$$
v\le \sum_{j\ne k}u_j(z_j)\le0.
$$
It follows from Proposition~\ref{prop:class-properties} that both $w_k$ and the sum belong to $\E$. The sum is independent of $z_k$, so its bounded truncations have zero Monge--Amp\`ere measure. Decreasing continuity and the pluriharmonicity of $h_k(z_k)$ give $\MA(w_k)=0$. Thus $\widetilde v\le w_k$. Since $w_k+g_k(z_k)=v$ for each $k$, we obtain
$$
\widetilde v+\max_k g_k(z_k)\le v.
$$
Since $g_k\ge u_k$ and $u_k\le0$, we also have $\varphi\ge v$, so $\varphi\in\E$.

Let $g_k^{(r)}$ denote the harmonic sweep of $g_k$ on $r\D$. It agrees with $g_k$ on $\{|\zeta|>r\}$. Since the least harmonic majorant of $g_k$ is zero, $g_k^{(r)}\uparrow0$ q.e. as $r\uparrow1$. If $\max_j|z_j|>r$, choose $k$ with $|z_k|>r$. Then
$$
\sum_{j=1}^ng_j^{(r)}(z_j)\le g_k(z_k)\le\varphi(z).
$$
For $r<r'<1$, the sum is therefore admissible for the sweep of $\varphi$ over $(r'\D)^n$. Letting $r\uparrow1$, we obtain $\widetilde\varphi=0$.
\end{proof}

In \cite[Example~5.3]{CegDir}, Cegrell constructed a bounded function in $\N$ whose Monge--Amp\`ere measure is not integrable against any strictly negative plurisubharmonic function. We give an example of a sum as in Proposition~\ref{prop:polydisc} for which the integrability assumption in \cite[Theorem~5.1]{ACLR} fails.

\begin{example}\label{ex:infinite-weight}
On $\D^2$, define $v(z,w)=u(z)+u(w)$, where
$$
u(\zeta)=-\sqrt{1-|\zeta|^2}+|\zeta+\zeta^2|^2-5.
$$
Then $v\in\N(\widetilde v)$, but
$$
\int_{\D^2}(-\psi)\MA(v)=\infty
$$
for every strictly negative $\psi\in\PSH(\D^2)$.
\end{example}
\begin{proof}
The function $u$ is bounded, negative, and subharmonic. Its least harmonic majorant is
$$
h(\zeta)=-3+2\operatorname{Re}\zeta,
$$
the harmonic extension of its continuous boundary values. It follows from Proposition~\ref{prop:polydisc} that $v\in\N(\widetilde v)$.

We set $u_0(\zeta)=-\sqrt{1-|\zeta|^2}$. A direct computation gives
$$
\Delta u_0=(2-|\zeta|^2)(1-|\zeta|^2)^{-3/2},\qquad
\MA(v)\ge2\ddc u_0(z)\otimes\ddc u_0(w).
$$
For $j\ge2$, let
$$
A_j=\{\zeta\in\D:2^{-j-1}<1-|\zeta|<2^{-j}\}.
$$
There exists $c>0$, independent of $j$, such that
$$
\int_{A_j}\ddc u_0\ge c2^{j/2}.
$$
We will prove that $-\psi\ge c_\psi2^{-j}$ on $A_j\times A_j$. Choose $c_0>0$ such that $\psi\le-c_0$ on the closed polydisc of radius $1/2$. For $(z,w)\in A_j\times A_j$, set $r=\max\{|z|,|w|\}$. Restriction to the disc $\zeta\mapsto(\zeta z/r,\zeta w/r)$ and comparison on $1/2<|\zeta|<1$ give
$$
\psi(z,w)\le\frac{c_0}{\log2}\log r,
\qquad -\psi(z,w)\ge\frac{c_0}{\log2}(1-r)\ge c_\psi2^{-j}.
$$
Consequently,
$$
\int_{A_j\times A_j}(-\psi)\MA(v)
\ge2c_\psi2^{-j}\left(\int_{A_j}\ddc u_0\right)^2
\ge2c_\psi c^2.
$$
The sets $A_j\times A_j$ are pairwise disjoint. Summing over $j$ proves the assertion.
\end{proof}

\subsection{Difference envelopes on the ball and the bidisc}\label{sec:ball}

Write $(z,w)\in\C\times\C^{n-1}$. The Cayley transform
$$
\tau=\frac{1+z}{1-z},\qquad \xi=\frac{w}{1-z},\qquad
x=\operatorname{Re}\tau,\qquad a=\|\xi\|^2
$$
maps $\B^n$ biholomorphically onto
$$
S_n=\{(\tau,\xi)\in\C\times\C^{n-1}:\operatorname{Re}\tau>\|\xi\|^2\}.
$$
Indeed,
$$
x-a=\frac{1-|z|^2-\|w\|^2}{|1-z|^2},\qquad
z=\frac{\tau-1}{\tau+1},\qquad w=\frac{2\xi}{\tau+1}.
$$
This biholomorphism preserves plurisubharmonic minorants and pluripolar sets. We compute envelopes on $S_n$ and use the Cegrell classes on the bounded domain $\B^n$.

\begin{proof}[Proof of Theorem~\ref{th:ball}]
For $t\ge0$ and $j\ge1$, we set
$$
F_j(t)=j\log(1+t/j)=\int_0^t\frac{dr}{1+r/j},\qquad
u_j=-x+F_j(a),\qquad u=-x+a.
$$
The integrands increase to one uniformly on bounded intervals. It follows that $u_j\uparrow u$ locally uniformly and $u_j\le u<0$. The complex Hessian of $F_j(\|\xi\|^2)$ has tangential and radial eigenvalues
$$
F_j'(a)=\frac1{1+a/j},\qquad
F_j'(a)+aF_j''(a)=\frac1{(1+a/j)^2},
$$
respectively. At $\xi=0$, the Hessian is $F_j'(0)$ times the identity. Since $-x$ is pluriharmonic, the Levi forms of $u_j$ and $u$ are nonnegative and have rank at most $n-1$. Their pullbacks to $\B^n$ are smooth negative functions in $\E$ and satisfy
$$
\MA(u_j)=\MA(u)=0.
$$

We set $v_j=P(u_j-u)=P(F_j(a)-a)$. We have $u_j=-x+F_j(a)\le F_j(a)-a$. Since $F_j(a)-a$ is continuous, Proposition~\ref{prop:envelope-properties} gives
$$
u_j(\tau,\xi)\le v_j(\tau,\xi)\le F_j(a)-a\qquad ((\tau,\xi)\in S_n).
$$
For $\|e\|=1$ and $|\lambda|<r<\sqrt{x}$, the maximum principle gives
$$
v_j(\tau,\lambda e)\le\sup_{|\mu|=r}v_j(\tau,\mu e)\le F_j(r^2)-r^2.
$$
Letting $r\uparrow\sqrt{x}$ yields $v_j(\tau,\xi)+x\le F_j(x)$ for $\|\xi\|^2<x$.
For fixed $\xi$, the function $g(x)=v_j(x,\xi)+x$ is convex on $(a,\infty)$ by invariance under imaginary translations of $\tau$. For $a<c<t<b$, we have
$$
\frac{g(t)-g(c)}{t-c}\le\frac{g(b)-g(t)}{b-t}
\le\frac{F_j(b)-g(t)}{b-t}\longrightarrow0\qquad(b\to\infty).
$$
Thus $g$ is nonincreasing. Since $v_j\le F_j(a)-a$, we also have
$$
\limsup_{x\downarrow a}(v_j(\tau,\xi)+x)\le F_j(a).
$$
It follows that $v_j\le-x+F_j(a)=u_j$. This proves the theorem.
\end{proof}

The functions $u_j$ and $u$ have the same boundary unbounded locus $\{(1,0)\}$. Their boundary values can differ elsewhere. For a unit vector $e\in\C^{n-1}$ the formulas in Theorem~\ref{th:ball} give
$$
\lim_{(z,w)\to(0,e)}u(z,w)=0,\qquad
\lim_{(z,w)\to(0,e)}u_j(z,w)=-1+j\log(1+1/j)<0.
$$

\begin{proof}[Proof of Corollary~\ref{pr:residual}]
In the coordinates on $S_n$, we have $\phi=-x$ and $u=-x+a$. The identity $g_u=u$ follows from \cite[Example~4.5]{Rash}. Since $\phi\le u_j\le u$, we obtain
$$
g_\phi\le g_{u_j}\le g_u=u.
$$
For $t>0$, we set
$$
w_t=-x+\frac{\|\xi\|^2}{|1+t\tau|^2}.
$$
The second term is the sum of the squared moduli of the holomorphic functions $\xi_k/(1+t\tau)$, $1\le k\le n-1$. Thus $w_t$ is plurisubharmonic. Since $|1+t\tau|\ge1+tx$, we have
$$
\frac{\|\xi\|^2}{|1+t\tau|^2}
\le a<x,\qquad
\frac{\|\xi\|^2}{|1+t\tau|^2}
\le\frac{x}{(1+tx)^2}\le\frac1{4t}.
$$
For every integer $m\ge1/(4t)$, we thus have
$$
w_t\le\min\{u,\phi+m\}\le\min\{u,u_j+m\}.
$$
It follows that $w_t\le g_\phi$ and $w_t\le P[u_j](u)\le u$. Since $w_t\uparrow u$ as $t\downarrow0$, we obtain
$$
g_\phi=g_{u_j}=g_u=u\quad\text{and}\quad P[u_j](u)=u.
$$
Moreover, $u_j\le u$ gives $P(u+m,u_j)=u_j$ for all $m\ge1$. Hence $P[u](u_j)=u_j$.

Finally, $\phi-g_\phi=-a$ and $\phi=-x\le-a$, so $\phi\le P(-a)$. For $\|e\|=1$ and $|\lambda|<r<\sqrt{x}$, continuity of $-a$ and the maximum principle give
$$
P(-a)(\tau,\lambda e)\le\sup_{|\mu|=r}P(-a)(\tau,\mu e)\le-r^2.
$$
Letting $r\uparrow\sqrt{x}$ yields $P(-a)(\tau,\xi)\le-x$ for every $\|\xi\|^2<x$. Hence
$$
P(\phi-g_\phi)=\phi,\qquad g_{P(\phi-g_\phi)}=g_\phi=u\ne0.
$$
The proof is completed.
\end{proof}

We give the deduction from \cite[Remark~4.4]{ACLR} mentioned in the introduction. Let $\phi(z)=\log|z_1|$ on $\B^n$, $n\ge2$, and write $z=(z_1,z')$. The computation in that remark gives
$$
g=g_\phi=\log\frac{|z_1|}{\sqrt{1-\|z'\|^2}}\quad\text{and}\quad P(\phi-g)=\phi.
$$
We set $v_j=P(\phi+j,0)$ and $w_j=P(v_j-g)$. Then $v_j\uparrow g$ q.e. Since $g\le0$ and $v_j\le\phi+j$, we have
$$
v_j\le w_j\le0,\qquad w_j-j\le P(\phi-g)=\phi.
$$
Hence $w_j\le P(\phi+j,0)=v_j$ and
$$
P(v_j-g)=v_j\uparrow g\not\equiv0\quad\text{q.e.}
$$

To see that $\phi\notin\E(\B^n)$, suppose otherwise. Since $\max\{\phi,-k\}$ depends only on $z_1$ and $n\ge2$, we obtain
$$
\MA(\phi)=\lim_{k\to\infty}\MA(\max\{\phi,-k\})=0.
$$
On the other hand, $\phi\le\log\|z\|$. Proposition~\ref{prop:polar-comparison} and Example~\ref{ex:polar-mass} give
$$
0=S(\phi)\ge S(\log\|z\|)=\delta_0,
$$
a contradiction. Moreover, if $v_j\in\E(\B^n)$ for some $j$, then $v_j-j\in\E(\B^n)$. Since $v_j-j\le\phi\le0$, Proposition~\ref{prop:class-properties} would imply $\phi\in\E(\B^n)$. Thus $v_j\notin\E(\B^n)$ for every $j$.

\begin{proposition}\label{pr:axis}
Let $n\ge2$ and let $f:[0,\infty)\to[0,\infty)$ be continuous with $f(t)\le ct$ for some $c>0$ and all $t\ge0$. Denote by $\widehat f$ its least concave majorant on $(0,\infty)$. If $w=P_{S_n}(-f(\|\xi\|^2))$, then
$$
w(\tau,0)=-\widehat f(x)\quad\text{and}\quad
w(\tau,\xi)\le-f(x),\qquad x=\operatorname{Re}\tau.
$$
The identity $w(\tau,\xi)=-f(x)$ holds on $S_n$ if and only if $f$ is concave.
\end{proposition}

\begin{proof}
The function $t\mapsto ct$ is a concave majorant. The pointwise infimum of all concave majorants is concave, so $\widehat f$ exists and is finite. For $0<a<t<b$, concavity and $\widehat f(b)\ge0$ give
$$
\widehat f(t)\ge\frac{b-t}{b-a}\widehat f(a)+\frac{t-a}{b-a}\widehat f(b)
\ge\frac{b-t}{b-a}\widehat f(a).
$$
Letting $b\to\infty$, we get $\widehat f(t)\ge\widehat f(a)$.

The function $-\widehat f(x)$ is plurisubharmonic. Since $\widehat f$ is nondecreasing and $f(0)=0$, we have
$$
-\widehat f(x)\le-f(a)\quad(0\le a<x).
$$
Hence $-\widehat f(x)\le w$. For a unit vector $e\in\C^{n-1}$ and $|\lambda|<r<\sqrt x$, the maximum principle gives
$$
w(\tau,\lambda e)\le\sup_{|\mu|=r}w(\tau,\mu e)\le-f(r^2).
$$
Letting $r\uparrow\sqrt x$, we obtain $w(\tau,\xi)\le-f(x)$. Invariance under imaginary translations of $\tau$ implies that $w(\tau,0)$ is convex in $x$. Thus $-w(\tau,0)$ is a concave majorant of $f$, and
$$
-\widehat f(x)\le w(\tau,0)\le-\widehat f(x).
$$
If $f$ is concave, the bounds $-\widehat f(x)\le w(\tau,\xi)\le-f(x)$ coincide. Conversely, equality $w(\tau,0)=-f(x)$ for all $x>0$ gives $f=\widehat f$ on $(0,\infty)$. Continuity at zero completes the proof.
\end{proof}

We now construct $w_j\uparrow u$ with $u$ as in Theorem~\ref{th:ball} and $P(w_j-u)\uparrow0$ locally uniformly.

\begin{example}\label{ex:radial}
On $S_n$, let $w_j=u-j^{-1}\log(1+a)$. For $G_j(t)=t-j^{-1}\log(1+t)$, we have
$$
G_j'(t)=1-\frac{1}{j(1+t)}\ge0
\quad\text{and}\quad
G_j'(t)+tG_j''(t)=1-\frac{1}{j(1+t)^2}\ge0.
$$
Thus $w_j=-x+G_j(a)$ are smooth negative maximal functions and $w_j\uparrow u$ locally uniformly. Since $t\mapsto j^{-1}\log(1+t)$ is concave, Proposition~\ref{pr:axis} gives
$$
P(w_j-u)=-\frac1j\log(1+x)\uparrow0
$$
locally uniformly. For each $j$, we have $w_j-u=-j^{-1}\log(1+a)\to-\infty$ as $a\to\infty$.
\end{example}

We next show that pointwise convergence may fail on an analytic disc even when all the functions are bounded and maximal.

\begin{example}\label{ex:bidisc}
On $\D^2$, there exist maximal functions $-1\le h_j\le h=|w|^2-1$ such that $h_j\uparrow h$ uniformly on compact subsets, but
$$
P(h_j-h)(z,0)=-1\qquad(z\in\D,\ j\ge1).
$$
Away from $\{w=0\}$, the envelopes increase to zero. Their regularized limit is zero on $\D^2$.
\end{example}

\begin{proof}
We set $m_k=4^k$ and define
$$
\begin{aligned}
\psi_k&=\max\{-1,2^{-k}\log(|w-z^{m_k}|/2)\},&
\varphi_j&=\sum_{k\ge j}\psi_k,\\
u_j&=\max\{-1,h+\varphi_j\},& h_j&=\widetilde u_j.
\end{aligned}
$$
The decreasing partial sums defining $\varphi_j$ have a plurisubharmonic limit, since
$$
\varphi_j(0,1/2)=2^{1-j}\log(1/4)>-\infty.
$$
Let $K\Subset\D^2\setminus\{w=0\}$ and $a=\min_K|w|>0$. For all sufficiently large $j$ and $k\ge j$, we have $\sup_K|z|^{m_k}\le a/2$. Hence $|w-z^{m_k}|\ge a/2$ on $K$ and
$$
0\le-\varphi_j\le\log(4/a)\sum_{k\ge j}2^{-k}
=2^{1-j}\log(4/a)\quad\text{on }K.
$$
Moreover, on $\D^2$ we have
$$
0\le h-u_j\le|w|^2.
$$
These two estimates imply that $u_j\uparrow h$ uniformly on compact subsets.

The functions $h$ and $\psi_k$ are maximal because each depends on one holomorphic coordinate. For $k\ge j$, the inequalities $h\le0$ and $\varphi_j\le\psi_k$ give
$$
u_j=\max\{-1,h+\varphi_j\}\le\psi_k.
$$
Since $h_j$ is the least maximal majorant of $u_j$, we obtain
$$
-1\le u_j\le h_j\le h,\qquad h_j\le\psi_k\quad(k\ge j).
$$
In particular, $h_j\uparrow h$ uniformly on compact subsets.

Fix $z_0\in\D$. We set
$$
t_k=e^{-2^k},\qquad \zeta_k=-(1-t_k)z_0^{m_k}.
$$
If $z_0\ne0$, then $4^k\log(1/|z_0|)>2^k$ for all sufficiently large $k$, hence $|z_0|^{m_k}<t_k$. This last inequality also holds for $z_0=0$. We set $w_k(z)=(1-t_k)z^{m_k}+\zeta_k$. For all large $k$, we have
$$
w_k(z_0)=0,\qquad |w_k(z)|\le1-t_k+|\zeta_k|<1,\qquad
|w_k(z)-z^{m_k}|<2t_k.
$$
Thus
$$
h_j(z,w_k(z))=\psi_k(z,w_k(z))=-1,\qquad h(z,w_k(z))=|w_k(z)|^2-1
$$
for $k\ge j$ sufficiently large. Since $h_j-h$ is upper semicontinuous, Proposition~\ref{prop:envelope-properties} gives
$$
P(h_j-h)(z,w_k(z))\le (h_j-h)(z,w_k(z))=-|w_k(z)|^2.
$$
For $|z_0|<r<1$ sufficiently close to $1$, we have $\min_{|z|=r}|w_k(z)|\ge(1-t_k)r^{m_k}-|\zeta_k|>0$. The maximum principle gives
$$
P(h_j-h)(z_0,0)\le-\min_{|z|=r}|w_k(z)|^2
\le-\bigl((1-t_k)r^{m_k}-|\zeta_k|\bigr)^2.
$$
Letting $r\uparrow1$, we obtain $P(h_j-h)(z_0,0)\le-(1-t_k-|\zeta_k|)^2$.
Letting $k\to\infty$ gives the upper bound $-1$. The constant $-1$ is a minorant, so equality holds. Away from $\{w=0\}$, the inequalities
$$
\varphi_j\le P(h_j-h)\le0
$$
give convergence to zero. The regularized limit is therefore zero throughout $\D^2$.
\end{proof}

\subsection{Truncated difference envelopes}\label{sec:clip}

We use the coordinates $(\tau,\xi)$ on $S_n$ from Section~\ref{sec:ball}, with $x=\operatorname{Re}\tau$ and $a=\|\xi\|^2<x$. Recall that $F_j(t)=j\log(1+t/j)$ and $u=-x+a$. We first prove the limit theorem directly in every dimension $n\ge2$.

\begin{proof}[Proof of Theorem~\ref{th:truncation}]
We fix $c>0$ and set
$$
D_j(t)=t-F_j(t)\quad(t\ge0),\qquad H_{j,c}(x)=-\min\{D_j(x),c\}.
$$
Since $D_j$ is increasing,
$$
H_{j,c}(x)\le T_c(u_j-u)\le T_cu_j-T_cu\le0.
$$
Fix $\tau$ and $\|e\|=1$. For $|\mu|=r<\sqrt{x}$ we have
$$
\bigl(T_cu_j-T_cu\bigr)(\tau,\mu e)
=\max\{-x+F_j(r^2),-c\}-\max\{-x+r^2,-c\}
\longrightarrow H_{j,c}(x)
$$
as $r\uparrow\sqrt{x}$. Since $T_cu_j-T_cu$ is continuous, for $|\lambda|<r$ the maximum principle gives
$$
P\bigl(T_cu_j-T_cu\bigr)(\tau,\lambda e)
\le\sup_{|\mu|=r}\bigl(T_cu_j-T_cu\bigr)(\tau,\mu e).
$$
Letting $r\uparrow\sqrt{x}$, we obtain
$$
P(H_{j,c}(x))\le P\bigl(T_c(u_j-u)\bigr)
\le P\bigl(T_cu_j-T_cu\bigr)\le H_{j,c}(x).
$$
The last envelope is a plurisubharmonic minorant of $H_{j,c}(x)$. Hence
\begin{equation}\label{eq:cuts}
v_{j,c}=P\bigl(T_c(u_j-u)\bigr)=P\bigl(T_cu_j-T_cu\bigr)=P(H_{j,c}(x)).
\end{equation}

Let $d>0$ be the unique solution of $D_j(d)=c$. We have $-c\le v_{j,c}\le0$ and $v_{j,c}=-c$ on $\{x\ge d\}$. If $a<d$, then
$$
v_{j,c}\le-\min\{D_j(x),c\}<-D_j(a)=T_c(u_j-u).
$$
Thus the contact set of $v_{j,c}$ with $T_c(u_j-u)$ is contained in $\{a\ge d\}\subset\{x>d\}$. On the latter open set $v_{j,c}$ is constant. Applying Proposition~\ref{prop:contact} on $\B^n$ to the bounded envelope of $T_c(u_j-u)$, we obtain $\MA(v_{j,c})=0$.

Convexity of $D_j$ and $D_j(0)=0$ give $\min\{D_j(x),c\}\le cx/d$. Hence $-cx/d\le v_{j,c}\le0$. We will prove that for every integer $1\le\ell\le j$ and $0\le a<x<d$,
\begin{equation}\label{eq:squeeze}
\frac{c}{D_\ell(d)}\bigl(-x+F_\ell(a)\bigr)
\le v_{j,c}(\tau,\xi)\le -c\frac{x-a}{d-a}.
\end{equation}
For $t>0$, the quotient $D_j'(t)/D_\ell'(t)=(\ell+t)/(j+t)$ is nondecreasing. Hence
$$
\frac{D_j(x)}{D_\ell(x)}
=\frac{\int_0^x \frac{\ell+t}{j+t}D_\ell'(t)\,dt}{\int_0^x D_\ell'(t)\,dt}
\le \frac{\ell+x}{j+x}=\frac{D_j'(x)}{D_\ell'(x)}.
$$
It follows that $(D_j/D_\ell)'\ge0$. For $0<x\le d$ we obtain $D_j(x)/D_\ell(x)\le c/D_\ell(d)$, and for $x\ge d$ we have $D_\ell(x)\ge D_\ell(d)$. Therefore
$$
\frac{c}{D_\ell(d)}(-x+F_\ell(a))
\le-\frac{c D_\ell(x)}{D_\ell(d)}\le H_{j,c}(x).
$$
Since the first function is plurisubharmonic on $S_n$, \eqref{eq:cuts} gives the lower bound.

For the upper bound, fix $\xi$. Invariance under imaginary translations of $\tau$ implies that $v_{j,c}$ is convex in $x$ on $(a,\infty)$. Its upper limit as $x\downarrow a$ is at most zero. At $x=d$ it equals $-c$, since $-c\le v_{j,c}\le H_{j,c}$. The chord between these two bounds gives the upper estimate in \eqref{eq:squeeze}.

Let $c_j>0$, and choose $d_j>0$ such that $D_j(d_j)=c_j$. We set $p_j=c_j/d_j$. If $jc_j\to\infty$, then $d_j\to\infty$ since
$$
c_j=D_j(d_j)=\int_0^{d_j}\frac{t}{j+t}\,dt\le\frac{d_j^2}{2j}.
$$
On each compact subset of $S_n$, we have $x<d_j$ for all large $j$. Dividing \eqref{eq:squeeze} by $p_j$ gives
$$
\frac{d_j}{D_\ell(d_j)}\bigl(-x+F_\ell(a)\bigr)
\le\frac{v_{j,c_j}}{p_j}
\le-\frac{x-a}{1-a/d_j}.
$$
For fixed $\ell$, we have $d_j/D_\ell(d_j)\to1$. The upper bound tends uniformly to $-x+a$ on the compact set. Letting $j\to\infty$ and then $\ell\to\infty$, and using the uniform convergence of $F_\ell(a)$ to $a$ on bounded intervals, we obtain
\begin{equation}\label{eq:normalized}
v_{j,c_j}/p_j\longrightarrow u\qquad\text{locally uniformly whenever }jc_j\to\infty.
\end{equation}

We set $q_j=d_j/j$. Then
$$
c_j/j=q_j-\log(1+q_j),\qquad
p_j=1-\frac{\log(1+q_j)}{q_j}.
$$
Thus $c_j/j\to b\in[0,\infty]$ implies $p_j\to\kappa(b)$. If $b=0$, the bounds $-p_jx\le v_{j,c_j}\le0$ give the asserted limit. For $0<b\le\infty$, we have $jc_j\to\infty$, so \eqref{eq:normalized} gives $v_{j,c_j}\to\kappa(b)u$ locally uniformly.
\end{proof}

For fixed $c>0$, Theorem~\ref{th:truncation} gives $v_{j,c}\to0$ locally uniformly as $j\to\infty$. For fixed $j$, the obstacles $T_c(u_j-u)$ decrease to $u_j-u$ as $c\to\infty$, so Proposition~\ref{prop:envelope-properties} and Theorem~\ref{th:ball} give $v_{j,c}\downarrow u_j$. Hence
$$
\lim_{c\to\infty}\lim_{j\to\infty}v_{j,c}=0,\qquad
\lim_{j\to\infty}\lim_{c\to\infty}v_{j,c}=u.
$$

\subsection{An exact formula for truncated envelopes}\label{sec:exact}

Let $n\ge2$. We use the coordinates $(\sigma,\eta)\in S_n$ and write $X=\operatorname{Re}\sigma$, $A=\|\eta\|^2$. For an increasing function $f\in C^2[0,1]$ with $f(0)=0$ and $f(1)=1$, we set
$$
H_f(X)=
\begin{cases}
-f(X),&0<X\le1,\\
-1,&X>1.
\end{cases}
$$
The obstacle $H_f(X)$ is invariant under imaginary translations of $\sigma$ and unitary transformations of $\eta$. Its envelope has the same invariance. We write
$$
\varphi_f(X,A)=P_{S_n}(H_f)(\sigma,\eta).
$$
For $j\ge1$ and $c>0$, let $d>0$ satisfy $D_j(d)=c$ and set $f(t)=D_j(td)/c$. The map
$$
(\tau,\xi)\longmapsto(\sigma,\eta)=(\tau/d,\xi/\sqrt d)
$$
is an automorphism of $S_n$. It follows from \eqref{eq:cuts} that
\begin{equation}\label{eq:scaling}
v_{j,c}(\tau,\xi)=c\varphi_f(x/d,a/d).
\end{equation}

\newpage
We will determine when $\varphi_f$ can be computed from the values of $H_f$ at two boundary points in the coordinates $(X,\log A)$.

\begin{theorem}\label{th:chord}
Let $f\in C^2[0,1]$ be increasing and strictly convex, with $f(0)=0$ and $f(1)=1$. For $0<t<1$, we set
$$
\gamma_f(t)=\frac{1-f(t)-(1-t)f'(t)}{(1-t)/t+\log t}.
$$
Then
$$
\varphi_f(X,A)=-1\quad(X\ge1),\qquad \varphi_f(X,0)=-X\quad(0<X<1).
$$
For $0<A<X<1$, let $t\in(0,X)$ be the unique solution of
\begin{equation}\label{eq:parameter}
A=t^p,\qquad p=\frac{1-X}{1-t}.
\end{equation}
We have
\begin{equation}\label{eq:chord-upper}
\varphi_f(X,A)\le-pf(t)-(1-p)<H_f(X).
\end{equation}
Equality in the first inequality of \eqref{eq:chord-upper} holds for every $0<A<X<1$ if and only if $\gamma_f$ is nondecreasing on $(0,1)$.
\end{theorem}

\begin{proof}
Since $f(X)\le X$ for $0\le X\le1$, we have
$$
\max\{-X,-1\}\le \varphi_f(X,A)\le H_f(X).
$$
This gives $\varphi_f=-1$ for $X\ge1$. On the axis $\eta=0$, the function $X\mapsto \varphi_f(X,0)$ is convex since it is subharmonic in $\sigma$ and independent of $\operatorname{Im}\sigma$. Since $\limsup_{X\downarrow0}\varphi_f(X,0)\le0$ and $\varphi_f(1,0)=-1$, convexity gives $\varphi_f(X,0)\le-X$ for $0<X<1$. Thus $\varphi_f(X,0)=-X$ there.

For $A>0$, we set $Y=\log A$ and $\psi(X,Y)=\varphi_f(X,e^Y)$. Fix a unit vector $e\in\C^{n-1}$. The function
$$
(\sigma,\zeta)\longmapsto P_{S_n}(H_f)(\sigma,e^{\zeta/2}e)
=\psi(\operatorname{Re}\sigma,\operatorname{Re}\zeta)
$$
is plurisubharmonic on $\{\operatorname{Re}\zeta<\log\operatorname{Re}\sigma\}$. Restriction to complex lines with real direction shows that $\psi$ is convex, hence continuous, on $\{(X,Y):Y<\log X\}$.

For $0<t<1$, we set
$$
\beta(t)=\frac{\log t}{1-t}\quad\text{and}\quad F(t)=\frac{1-f(t)}{1-t}.
$$
Since
$$
\beta'(t)=\frac{(1-t)/t+\log t}{(1-t)^2}>0,
$$
$\beta$ maps $(0,1)$ bijectively onto $(-\infty,-1)$. If $0<A<X<1$, then $Y/(1-X)<\beta(X)$. Thus there is a unique $t\in(0,X)$ with $\beta(t)=Y/(1-X)$, which is \eqref{eq:parameter}. For $r>0$,
$$
(X,Y-r)=p(t,\log t-r)+(1-p)(1,-r).
$$
It follows from the convexity of $\psi$ that
\begin{align*}
\psi(X,Y-r)&\le p \psi(t,\log t-r)+(1-p)\psi(1,-r)\\
&\le-pf(t)-(1-p).
\end{align*}
Letting $r\downarrow0$ gives the first inequality of \eqref{eq:chord-upper}. The second follows from the strict convexity of $f$ and $X=pt+(1-p)$.

Define $K$ on $(-\infty,-1)$ by $K(\beta(t))=F(t)$. Then
$$
K'(\beta(t))=\frac{F'(t)}{\beta'(t)}=\gamma_f(t)>0,
$$
where the last inequality follows from $f(1)>f(t)+(1-t)f'(t)$. We also have
\begin{equation}\label{eq:chord-perspective}
-pf(t)-(1-p)=-1+(1-X)K\left(\frac{Y}{1-X}\right).
\end{equation}
Suppose that $\psi(X,Y)$ equals the right-hand side of \eqref{eq:chord-perspective} for all $0<X<1$ and $Y<\log X$. For fixed $X$, convexity in $Y$ implies that $K$ is convex on $(-\infty,\beta(X))$. Letting $X\uparrow1$, we see that $K$ is convex on $(-\infty,-1)$. Hence $\gamma_f$ is nondecreasing.

Conversely, assume that $\gamma_f$ is nondecreasing. Then $K$ is convex. Fix $0<A<X<1$ and let $t$ be given by \eqref{eq:parameter}. We set
$$
q=\gamma_f(t),\qquad b=F(t)-q\beta(t)=f'(t)+q/t,\qquad
L(r,y)=-1+b(1-r)+qy.
$$
For $0<r<1$, the tangent line inequality for $K$ gives
$$
F(r)=K(\beta(r))\ge K(\beta(t))+q(\beta(r)-\beta(t))=b+q\beta(r).
$$
Multiplying by $1-r$, we obtain $L(r,\log r)\le-f(r)$. Since $b>q>0$, for $r\ge1$ we have
$$
L(r,\log r)\le-1-(b-q)(r-1)\le-1.
$$
Thus $w(\sigma,\eta)=L(\operatorname{Re}\sigma,\log\|\eta\|^2)$, with value $-\infty$ on $\{\eta=0\}$, is a plurisubharmonic minorant of $H_f$. Since $Y=(1-X)\beta(t)$, we obtain
$$
\varphi_f(X,A)\ge L(X,Y)=-1+(1-X)F(t)=-pf(t)-(1-p).
$$
Together with \eqref{eq:chord-upper}, this proves the assertion.
\end{proof}

For every $f$ in Theorem~\ref{th:chord}, the contact set in $S_n$ is
$$
\{\varphi_f=H_f\}=\{X\ge1\}.
$$
Indeed, \eqref{eq:chord-upper} gives strict inequality for $0<A<X<1$, and $\varphi_f(X,0)=-X<-f(X)$ for $0<X<1$.

The following sufficient condition is convenient for the functions in \eqref{eq:scaling}.

\begin{corollary}\label{cor:convex-slope}
Under the assumptions of Theorem~\ref{th:chord}, if $r\mapsto rf'(r)$ is convex on $[0,1]$, then
\begin{equation}\label{eq:chord}
\varphi_f(X,A)=-pf(t)-(1-p)\qquad(0<A<X<1),
\end{equation}
where $t$ and $p$ are given by \eqref{eq:parameter}.
\end{corollary}
\begin{proof}
For $0<t<1$, we set $B(t)=\int_t^1(1-r)r^{-2}\,dr$ and $W(t)=t^2f''(t)$. Integration by parts and differentiation give
\begin{equation}\label{eq:gamma-derivative}
\gamma_f(t)=\frac{1}{B(t)}\int_t^1\frac{1-r}{r^2}W(r)\,dr,\qquad
\gamma_f'(t)=\frac{1-t}{t^2B(t)}\bigl(\gamma_f(t)-W(t)\bigr).
\end{equation}
Let $G(r)=rf'(r)$. Then $W(r)=rG'(r)-G(r)$. Since $G$ is convex, for $0<t<r<1$ we have
$$
W(r)-W(t)=rG'(r)-tG'(t)-G(r)+G(t)
\ge t(G'(r)-G'(t))\ge0.
$$
It follows from \eqref{eq:gamma-derivative} that $\gamma_f(t)\ge W(t)$ and $\gamma_f'(t)\ge0$. Theorem~\ref{th:chord} gives \eqref{eq:chord}.
\end{proof}

For $f(r)=D_j(rd)/c$ with $D_j(d)=c$, we have
$$
rf'(r)=\frac{d^2}{c}\frac{r^2}{j+rd},\qquad
\left(\frac{r^2}{j+rd}\right)''=\frac{2j^2}{(j+rd)^3}>0.
$$
Thus \eqref{eq:scaling} and \eqref{eq:chord} give
$$
v_{j,c}(\tau,\xi)=-pD_j(td)-(1-p)c
\qquad(0<a<x<d),
$$
where $t,p$ satisfy \eqref{eq:parameter} for $X=x/d$ and $A=a/d$. For $f(r)=r^2$, formula~\eqref{eq:chord} reduces to
$$
\varphi_f(X,A)=-X+(1-X)t.
$$

The convexity of $rf'(r)$ is not necessary for \eqref{eq:chord}.

\begin{example}\label{ex:nonconvex-slope}
For $0\le r\le1$, we set
$$
G(r)=(8r-1)^2+\frac1{16},\qquad
c=\int_0^1(1-r)G(r)\,dr,\qquad
f(t)=\frac1c\int_0^t(t-r)G(r)\,dr.
$$
Then $f(0)=0$, $f(1)=1$ and $cf''=G>0$. With the notation of \eqref{eq:gamma-derivative}, $W(r)=r^2G(r)/c$ is increasing on $[1/8,1]$. Hence $\gamma_f(t)\ge W(t)$ for $1/8\le t<1$. For $0<t\le1/8$, we have $B(t)<1/t$, $G(t)\le17/16$, and $G(r)\ge9$ on $[1/2,1]$. Thus
$$
c\gamma_f(t)\ge t\int_{1/2}^1 9(1-r)\,dr
=\frac{9t}{8}>\frac{17t}{128}\ge t^2G(t)=cW(t).
$$
It follows that $\gamma_f'\ge0$, so \eqref{eq:chord} holds. On the other hand,
$$
c\bigl(rf'(r)\bigr)''=2(8r-1)(16r-1)+\frac18
$$
equals $-1/8$ at $r=3/32$.
\end{example}

In Appendix~\ref{app:three}, we give an example with $f''>0$ for which \eqref{eq:chord} fails. We end this section with the normalized limits of $v_{j,c_j}$.

\begin{corollary}\label{cor:rate}
Let $n\ge2$, $c_j>0$, and $D_j(d_j)=c_j$. If $jc_j\to\infty$, then $(d_j/c_j)v_{j,c_j}\to u$ locally uniformly. If $jc_j\to q\in(0,\infty)$, then $v_{j,c_j}/c_j$ converges uniformly on $S_n$ to the envelope in Theorem~\ref{th:chord} for $f(t)=t^2$ in the coordinates
$$
X=x/\sqrt{2q},\qquad A=a/\sqrt{2q}.
$$
\end{corollary}
\begin{proof}
The first assertion is \eqref{eq:normalized}. For the second, $jD_j(t)\to t^2/2$ uniformly on bounded intervals, since $jD_j'(t)=jt/(j+t)$. Monotonicity and $jD_j(d_j)=jc_j\to q$ give $d_j\to\sqrt{2q}$. Therefore
$$
-\min\{D_j(x)/c_j,1\}\longrightarrow -\min\{x^2/(2q),1\}
$$
uniformly for $x>0$. Indeed, convergence is uniform on bounded intervals, and both sides equal $-1$ beyond any fixed $r>\sqrt{2q}$ once $j$ is large. The result follows from \eqref{eq:cuts} and the supremum norm estimate in Proposition~\ref{prop:envelope-properties}.
\end{proof}

For fixed $c>0$, the relation $D_j(d_j)=c$ gives $d_j\sim\sqrt{2jc}$, so $\sqrt{2j/c}\,v_{j,c}\to u$ locally uniformly. If $c_j=(1-\log2)j$, then $d_j=j$ and the limit of $v_{j,c_j}$ is $(1-\log2)u$. If $c_j=j^2$, the limit is $u$. Finally, if $jc_j\to0$, then $d_j\to0$ by the same monotonicity argument as in Corollary~\ref{cor:rate}. Since $v_{j,c_j}=-c_j$ for $x\ge d_j$, we have $v_{j,c_j}/c_j=-1$ eventually on each compact subset of $S_n$.

\clearpage
\appendix
\section{An affine region determined by three boundary points}\label{app:three}

We construct an increasing function $f$ with $f''>0$ such that $\varphi_f$ is affine in $(X,\log A)$ on an open triangle. Its vertices lie on the boundary $Y=\log X$. At the centroid, the first inequality in \eqref{eq:chord-upper} is strict.

\begin{example}\label{ex:triangle}
Let $t_1=17/20$, $t_2=18/20$, and $t_3=19/20$. Let $G$ be the polynomial of degree at most five satisfying
$$
G(t_k)=\log t_k,\qquad G'(t_k)=1/t_k\quad(1\le k\le3).
$$
We set
$$
c=10-G(1)+G(0),\qquad
f(t)=\frac{10t-G(t)+G(0)}c,\qquad
L(X,Y)=\frac{-10X+Y-G(0)}c.
$$
Then $f(0)=0$, $f(1)=1$ and $f',f''>0$ on $[0,1]$. For $\varphi_f$ as in Theorem~\ref{th:chord}, we have
$$
\varphi_f(X,A)=L(X,\log A)
$$
whenever $(X,\log A)$ lies in the interior of the triangle with vertices $(t_k,\log t_k)$, $1\le k\le3$.
\end{example}

\begin{proof}
We set $b_{2k-2}=b_{2k-1}=t_k$ for $1\le k\le3$. The Newton interpolation formula gives
$$
G(t)=\log t_1+\sum_{k=1}^5c_k\prod_{j=0}^{k-1}(t-b_j).
$$
For each $1\le k\le5$, the mean value formula for divided differences gives some $a_k\in[t_1,t_3]$ such that
$$
c_k=[b_0,\ldots,b_k]\log=\frac{(\log)^{(k)}(a_k)}{k!}
=\frac{(-1)^{k-1}}{ka_k^k}.
$$
Since each factor has absolute value at most one on $[0,1]$, we obtain
$$
|G'|\le\sum_{k=1}^5(20/17)^k<9.
$$
It follows that $c>0$ and $f'>0$. For $t\le t_1$, each contribution to $G''$ is nonpositive and $2c_2\le-1$. For $t_1\le t\le1$, each factor has absolute value at most $3/20$, so
$$
G''(t)\le-1+\sum_{k=3}^5(k-1)(3/20)^{k-2}(20/17)^k<0.
$$
Hence $f''>0$ throughout $[0,1]$.

For $t\in(0,1]\setminus\{t_1,t_2,t_3\}$, the Hermite formula reads
$$
\log t-G(t)=\frac{(\log)^{(6)}(a)}{6!}\prod_{k=1}^3(t-t_k)^2
=-\frac{1}{6a^6}\prod_{k=1}^3(t-t_k)^2<0,
$$
where $\min\{t,t_1\}<a<\max\{t,t_3\}$. Since $G(t_k)=\log t_k$, we have
$$
H_f(t)-L(t,\log t)=\frac{G(t)-\log t}c\ge0
\qquad(0<t\le1),
$$
with equality precisely at $t_1,t_2,t_3$. For $t>1$, the derivative of this difference is $(10-1/t)/c>0$. Since $Y<\log X$ in the domain of $\psi(X,Y)=\varphi_f(X,e^Y)$, we have
$$
L(X,Y)<L(X,\log X)\le H_f(X).
$$
The function $w(\sigma,\eta)=L(\operatorname{Re}\sigma,\log\|\eta\|^2)$ is plurisubharmonic, with value $-\infty$ on the axis. Hence $L(X,Y)\le\psi(X,Y)$.

Let $(X,Y)=\sum_{k=1}^3p_k(t_k,\log t_k)$, where $p_k>0$ and $\sum_{k=1}^3p_k=1$. Strict concavity of the logarithm gives $Y<\log X$. As in the proof of Theorem~\ref{th:chord}, $\psi$ is convex and continuous. For $r>0$ we obtain
$$
\psi(X,Y-r)\le\sum_{k=1}^3p_k \psi(t_k,\log t_k-r)
\le\sum_{k=1}^3p_k H_f(t_k)=L(X,Y).
$$
Letting $r\downarrow0$ gives $\psi(X,Y)=L(X,Y)$.

At the centroid, $X=9/10$ and $A=(t_1t_2t_3)^{1/3}$. Let $t,p$ be as in \eqref{eq:parameter}. Since $L(t,\log t)\le-f(t)$, $L(1,0)<-1$, and $1-p>0$, we have
$$
\varphi_f(X,A)=p L(t,\log t)+(1-p)L(1,0)<-pf(t)-(1-p).
$$
\end{proof}

We now realize $\varphi_f$ as a difference envelope of maximal functions on $\B^2$. We set $\bar f(t)=f(\min\{t,1\})$ for $t\ge0$ and choose $b>0$ such that
$$
b\max_{0\le t\le1}(f'(t)+tf''(t))<1.
$$
On $S_2$, let $X=\operatorname{Re}\sigma$, $A=|\eta|^2$ and
$$
u=-X+A,\qquad v=-X+A-b\bar f(A).
$$
For $F(t)=t-b\bar f(t)$, we have
$$
(tF'(t))'=
\begin{cases}
1-b(f'(t)+tf''(t))>0,&0<t<1,\\
1,&t>1.
\end{cases}
$$
The jump of $tF'(t)$ at $t=1$ equals $bf'(1)>0$. The radial Laplacian formula shows that $F(|\eta|^2)$ is subharmonic. Hence $v\le u<0$ are locally bounded plurisubharmonic functions. Since $-X$ is pluriharmonic and $A,F(A)$ depend only on $\eta$, regularization in $\eta$ gives
$$
(\ddc u)^2=(\ddc v)^2=0.
$$
Their pullbacks to $\B^2$ are maximal functions in $\E(\B^2)$.

Finally, $H_f(X)\le-\bar f(A)$ for $A<X$, and $-\bar f(r^2)\to H_f(X)$ as $r\uparrow\sqrt X$. Applying the maximum principle on the discs with $\sigma$ fixed as in \eqref{eq:cuts}, we obtain
$$
P_{S_2}(v-u)=b P_{S_2}(-\bar f(A))=b \varphi_f(X,A).
$$

\section*{Acknowledgments}

Thai Duong Do thanks the Department of Mathematics at the National University of Singapore (NUS) for its hospitality during his stay as a Visiting Senior Research Fellow. He acknowledges financial support from the Singapore National Academy of Science (SNAS) and the National Research Foundation (NRF), Singapore, through the SG Academies South-East Asia Fellowship (SASEAF) Programme for the project ``Math, Sobolev Space'' (Grant No.~\mbox{E-146-00-0039-01}).

\bigskip
\noindent\begin{minipage}{\textwidth}
\small\raggedright
\textsc{Thai Duong Do}\par
Institute for Artificial Intelligence, VNU University of Engineering and Technology,\\
Vietnam National University, Hanoi, Vietnam\par
Department of Mathematics, National University of Singapore,\\
10 Lower Kent Ridge Road, Singapore 119076\par
\href{mailto:dtduong@vnu.edu.vn}{\nolinkurl{dtduong@vnu.edu.vn}},\enspace
\href{mailto:dtduong@nus.edu.sg}{\nolinkurl{dtduong@nus.edu.sg}}\par
\medskip
\textsc{Van Thien Nguyen}\par
FPT University, Education Zone, Hoa Lac High-Tech Park,\\
Km~29, Thang Long Boulevard, Hoa Lac Ward, Hanoi, Vietnam\par
\href{mailto:thiennv15@fe.edu.vn}{\nolinkurl{thiennv15@fe.edu.vn}}
\end{minipage}
\end{document}